\documentclass{ifacconf}

\usepackage[sort]{natbib}        % required for bibliography

\usepackage{mathtools}
\mathtoolsset{showonlyrefs}
\usepackage{amsmath,amssymb,amsfonts}
\usepackage{graphicx}
\usepackage{textcomp}
\usepackage[T1]{fontenc}
\usepackage{euscript}
\usepackage{xcolor}
\usepackage{epsfig}
\usepackage{listings}
\usepackage{longtable}
\usepackage{multirow}
\usepackage{epstopdf}
\usepackage{bm}
\usepackage{makecell}
\usepackage{matlab-prettifier}
\usepackage{mathrsfs}
\newtheorem{theorem}{\bf \text{Theorem}}

\newtheorem{assumption}{\bf \text{Assumption}}

\newtheorem{lemma}{\bf \text{Lemma}}
\newtheorem{remark}{\bf \text{Remark}}

\newcommand{\E}{{\mathbb E}}

\newcommand{\R}{{\mathbb R}}
\makeatletter
\newcommand{\rmnum}[1]{\romannumeral #1}
\newcommand{\Rmnum}[1]{\expandafter \@slowromancap\romannumeral #1@}
\makeatother

\DeclareMathOperator*{\rank}{rank}

\DeclareMathOperator*{\Tr}{Tr}

\DeclareMathOperator*{\EB}{EB}

\DeclareMathOperator*{\tb}{b}

\DeclareMathOperator*{\XMSE}{XMSE}
\DeclareMathOperator*{\ML}{ML}

\DeclareMathOperator*{\MSE}{MSE}

\DeclareMathOperator*{\Bayes}{Bayes}

\DeclareMathOperator*{\FIT}{FIT}
\DeclareMathOperator*{\EFIT}{EFIT}

\DeclareMathOperator*\argmin{arg\,min}
\DeclareMathOperator*\argmax{arg\,max}
\def\pf{\textit{Proof. }}
\allowdisplaybreaks[4]
\begin{document}
\begin{frontmatter}

\title{Improved Local Performance Robustness of the XMSE-matching Bayes Estimator over the Empirical Bayes Estimator\thanksref{footnoteinfo}} 

\thanks[footnoteinfo]{This work was supported by VINNOVA Competence Center for Advanced BioProduction by Continuous Processing (AdBIOPRO) under contract [2022-03170], and by the Swedish Research Council under contract [2019-04956] and contract [2025-04833].}

\author[JWHWH]{Yue Ju} 
\author[JWHWH]{Ying Wang} 
\author[JWHWH]{Jiabao He}
\author[JWHWH]{Bo Wahlberg}
\author[JWHWH,H]{H\r{a}kan Hjalmarsson}

\address[JWHWH]{Department of Decision and Control Systems, School of Electrical Engineering and Computer Science, KTH Royal Institute of Technology, 10044 Stockholm, Sweden (e-mails: yuej@kth.se, yinwang@kth.se, jiabaoh@kth.se, bo@kth.se, hjalmars@kth.se)}
\address[H]{Competence Centre for Advanced BioProduction by Continuous Processing (AdBIOPRO), KTH Royal Institute of Technology,\\ 10044 Stockholm, Sweden}

\begin{abstract}                % Abstract of 50--100 words
This paper considers the linear regression model with Gaussian likelihood. It focuses on the empirical Bayes (EB) estimator with hyper-parameters estimated by maximizing marginal likelihood and the corresponding generalized Bayes estimator with the same excess mean squared error (XMSE). The XMSE is an asymptotic yet analytical measure of the mean squared error (MSE) difference between the estimator of interest and the maximum likelihood estimator. Under small hyper-parameter perturbations, the estimation performance of the EB estimator varies at most at first order, while that of the XMSE-matching Bayes estimator varies at most at second order. Here, estimation performance is quantified in terms of the MSE and expected FIT. These theoretical results are supported by numerical simulations.  
\end{abstract}


\end{frontmatter}
%===============================================================================

\section{Introduction}\label{sec: introduction}

Bayesian inference has its origin in \cite{Bayes1763} and has been extensively developed and widely used across a broad range of fields. It combines the likelihood with the weighting function (prior) to form the basis of statistical inference and decision making. The likelihood is determined by the adopted model and the observed data, while the weighting function encodes available information about the unknown quantities. The resulting inference and decisions can therefore be sensitive to perturbations in either the likelihood or the weighting function. 

Such potential sensitivity of Bayesian inference and decision procedures has received considerable attention in the literature. In \cite{BB1986,Lavine1991,Ho2023}, the weighting function, the likelihood, or both are allowed to vary over the prescribed classes, and sensitivity is assessed through the resulting ranges of posterior probabilities, means, and expectations. This line of work concerns the \emph{global} sensitivity of Bayesian quantities over a class of specifications and therefore falls within the robust Bayes framework. In contrast, another line of work studies the \emph{local} sensitivity to small perturbations around a given specification. In \cite{Gustafson1996}, a functional derivative of posterior expectations with respect to (w.r.t.) the weighting function is derived, and under this functional sensitivity measure, Jeffreys weighting function is characterized as the one to which inference is least sensitive. In \cite{CG1998, ZIT2011}, the local sensitivity of posterior quantities is studied w.r.t. the simultaneous perturbations of the weighting function, sampling model, and observed data. In \cite{Millar2004}, the local sensitivity of Bayes estimators to hyper-parameter perturbations in the weighting function is analyzed through the first and second order derivatives w.r.t. hyper-parameters. In \cite{JZJ25}, an infinitesimal perturbation method is developed to estimate the local sensitivity of posterior statistics to hyper-parameter perturbations from Gibbs sampling output.

This paper studies the linear regression model with Gaussian likelihood. It focuses on the EB estimator by using the maximum marginal likelihood hyper-parameter estimator, and the corresponding XMSE-matching generalized Bayes estimator. The XMSE, first introduced in \cite{JCWH26}, is an asymptotic yet analytical performance measure. In \cite{JWHWH26}, the XMSE-matching Bayes estimate is shown to be locally more robust to small hyper-parameter perturbations than the EB estimate. Moreover, the robustness in estimation performance is also observed numerically in \cite[Section~\Rmnum{6}]{JWHWH26}. Motivated by these observations, the present paper provides a rigorous theoretical analysis of the performance-level sensitivity of the two estimators in terms of their MSE and expected FIT. Extending the estimate-level sensitivity analysis in \cite{JWHWH26} to the performance level is \emph{nontrivial}, since these performance measures additionally involve expectations w.r.t. the measurement noise.

The main contribution of this paper is as follows.
\begin{itemize}
\item Under small hyper-parameter perturbations, the estimation performance of the EB estimator is shown to vary at most at first order, while that of the XMSE-matching Bayes estimator varies at most at second order, measured by the MSE and expected FIT.
\end{itemize}

The remaining part of this paper is organized as follows. In Section~\ref{sec: preliminaries and problem statement}, we introduce the preliminaries and problem statement. Section~\ref{sec: performance sensitivities} derives the performance-level sensitivity of the EB and Bayes estimators, and Section~\ref{sec: simulation} presents numerical simulations. Section~\ref{sec: conclusion} concludes this paper. Proofs of theorems are given in Appendices~A--B.

\textbf{Notation.} The set of $m_{1}\times m_{2}$ real matrices is denoted ${\R}^{m_{1}\times m_{2}}$. The $m\times m$ identity matrix is denoted by $\mathbf{I}_{m}$. The $(k,l)$th entry, transpose, and inverse of a matrix $\mathbf{A}$ are denoted by $[\mathbf{A}]_{k,l}$, $\mathbf{A}^{\top}$, and $\mathbf{A}^{-1}$, respectively. For a symmetric matrix $\mathbf{A}$, its positive (semi)definiteness and negative (semi)definiteness are denoted by $\mathbf{A}\succ (\succeq)0$ and $\mathbf{A}\prec(\preceq)0$, respectively. Similarly, $\mathbf{A}\preceq \mathbf{B}$ is equivalent to $\mathbf{A}-\mathbf{B}\preceq 0$. The partial derivative of a scalar function $f(\bm{x}):\R^{m}\to\R$ w.r.t. $[\bm{x}]_{k}$ is denoted ${\partial f(\bm{x})}/{\partial [\bm{x}]_{k}}$. Its gradient and Hessian w.r.t. $\bm{x}$ are denoted $\nabla_{x}f(\bm{x})\in\R^{m}$ and $\nabla^2_{xx}f(\bm{x})\in\R^{m\times m}$, where $[\nabla_{x}f(\bm{x})]_{k}\coloneqq {\partial f(\bm{x})}/{\partial [\bm{x}]_{k}}$ and $[\nabla^2_{xx}f(\bm{x})]_{k,l}={\partial^2 f(\bm{x})}/{\partial [\bm{x}]_{k}\partial [\bm{x}]_{l}}$ for $k,l=1,\cdots,m$. The mathematical expectation of a random vector $\bm{a}$ is denoted $\E(\bm{a})$. A Gaussian distributed random vector $\bm\xi\in\R^{m}$ with mean $\bm{a}\in\R^{m}$ and covariance matrix $\mathbf{A}\in\R^{m\times m}$ is denoted $\bm{\xi}\sim\mathcal{N}(\bm{a},\mathbf{A})$. The rank of a matrix is denoted $\rank(\cdot)$. The Euclidean norm of a vector and the spectral norm of a matrix are both denoted $\|\cdot\|_{2}$. The trace and determinant of a square matrix are denoted $\Tr(\cdot)$ and $\det(\cdot)$, respectively. 
% For $\bm{a}\in\R^{m}$, $\diag\{\bm{a}\}$ denotes the $m\times m$ diagonal matrix whose diagonal entries are components of $\bm{a}$. 

\vspace{-1mm}
\section{Preliminaries and Problem Statement}\label{sec: preliminaries and problem statement}
\vspace{-2mm}

This paper considers the linear regression model, given by
\begin{align}\label{eq: linear regression model}
\bm{Y}=\mathbf{\Phi}\bm\theta+\bm{E},
\end{align}
where $\bm{Y}\in\R^{N}$ denotes the measured output vector, $\mathbf{\Phi}\in\R^{N\times n_{\theta}}$ represents the deterministic and known regression matrix, which has full column rank with $N\geq n_{\theta}$, i.e., $\rank(\mathbf{\Phi})=n_{\theta}$, and $\bm\theta\in\R^{n_{\theta}}$ is the model parameter vector to be estimated. The measurement noise vector $\bm{E}\in\R^{N}$ is Gaussian distributed with zero mean and covariance $\sigma^2\mathbf{I}_{N}$, i.e., $\bm{E}\sim\mathcal{N}(\bm{0},\sigma^2\mathbf{I}_{N})$. Let $\bm\theta_{0}\in\R^{n_{\theta}}$ denote the true value of $\bm\theta$. The average performance of an estimator $\hat{\bm\theta}_{N}\in\R^{n_{\theta}}$ is typically measured by its mean squared error (MSE),
\begin{align}\label{eq: def of MSE}
\MSE(\hat{\bm\theta}_{N})\coloneqq \E(\|\hat{\bm\theta}_{N}-\bm\theta_{0}\|_{2}^2),
\end{align}
where the expectation is w.r.t. the measurement noise $\bm{E}$. A smaller $\MSE(\hat{\bm\theta}_{N})$ indicates better average performance. Below, we introduce several commonly used estimators.

\vspace{-1mm}

\subsection{Maximum likelihood and Bayes estimators}\label{subsec: ML and EB estimators}

\vspace{-2mm}

For the linear regression model in \eqref{eq: linear regression model}, a classical estimator of $\bm\theta$ is the maximum likelihood (ML) estimator, given by
\begin{align}\label{eq: def of ML estimator}
\hat{\bm\theta}^{\ML}={\argmax}_{\bm\theta\in\R^{n_{\theta}}}p(\bm{Y}|\bm\theta)=(\mathbf{\Phi}^{\top}\mathbf{\Phi})^{-1}\mathbf{\Phi}^{\top}\bm{Y},
\end{align}
where $p(\bm{Y}|\bm\theta)$ is the probability density function (pdf) of $\bm{Y}|\bm\theta\sim\mathcal{N}(\mathbf{\Phi}\bm\theta,\sigma^2\mathbf{I}_{N})$. It is well known that $\hat{\bm\theta}^{\ML}$ in \eqref{eq: def of ML estimator} is unbiased, but may have a large variance.

To achieve a better bias-variance trade-off, a natural way is to introduce shrinkage through Bayes estimation. Given a weighting function $\pi(\bm\theta)\geq 0$ and under squared loss, a generalized Bayes estimator is defined as
\begin{align}
\hat{\bm\theta}^{\Bayes}=&{\argmin}_{\hat{\bm\theta}_{N}\in\R^{n_{\theta}}}
{\textstyle \int} \|\hat{\bm\theta}_{N}-\bm\theta\|_{2}^2\tfrac{p(\bm{Y}|\bm\theta)\pi(\bm\theta)}{\int p(\bm{Y}|\bm\theta)\pi(\bm\theta)d\bm\theta}d\bm\theta\nonumber\\
\label{eq: def of Bayes estimator}
=&\tfrac{\int \bm\theta p(\bm{Y}|\bm\theta)\pi(\bm\theta)d\bm\theta}{\int p(\bm{Y}|\bm\theta)\pi(\bm\theta)d\bm\theta},
\end{align}
where $\pi(\bm\theta)$ is allowed to be improper, i.e., $\int \pi(\bm\theta)d\bm\theta=\infty$. In particular, for a flat (constant) weighting function, i.e., $\pi(\bm\theta)\propto 1$, the resulting generalized Bayes estimator $\hat{\bm\theta}^{\Bayes}$ in \eqref{eq: def of Bayes estimator} reduces to the ML estimator $\hat{\bm\theta}^{\ML}$ in \eqref{eq: def of ML estimator}.

In practice, rather than specifying a fixed weighting function $\pi(\bm\theta)$, one often considers a family of weighting functions $\pi(\bm\theta|\bm\eta)$ indexed by hyper-parameter $\bm\eta\in\mathcal{D}_{\eta}\subseteq\R^{n_{\eta}}$. Empirical Bayes (EB) estimation first estimates $\bm\eta$ using observed data and then substitutes the estimate of $\bm\eta$ into \eqref{eq: def of Bayes estimator}. In this work, we estimate $\bm\eta$ by minimizing the negative logarithm of the marginal likelihood, which is a standard EB hyper-parameter estimation method. The resulting EB estimator takes the form
\begin{subequations}\label{eq: complete def of EB estimator}
\noeqref{eq: def of EB estimator}\noeqref{eq: def of EB hyper-parameter estimator}\noeqref{eq: def of F_EB}
\begin{align}\label{eq: def of EB estimator}
\hat{\bm\theta}^{\EB}(\hat{\bm\eta}_{\EB})=&\tfrac{\int \bm\theta p(\bm{Y}|\bm\theta)\pi(\bm\theta|\hat{\bm\eta}_{\EB})d\bm\theta}{\int p(\bm{Y}|\bm\theta)\pi(\bm\theta|\hat{\bm\eta}_{\EB})d\bm\theta},\\
\label{eq: def of EB hyper-parameter estimator}
\hat{\bm\eta}_{\EB}=&{\argmin}_{\bm\eta\in\mathcal{D}_{\eta}}\mathscr{F}_{\EB}(\bm\eta),\\
\label{eq: def of F_EB}
\mathscr{F}_{\EB}(\bm\eta)=&-\log[{\textstyle\int} p(\bm{Y}|\bm\theta)\pi(\bm\theta|\bm\eta)d\bm\theta].
\end{align}
\end{subequations}
For conciseness, $\hat{\bm\theta}^{\EB}(\hat{\bm\eta}_{\EB})$ in \eqref{eq: def of EB estimator} is referred to as the EB estimator throughout this paper. 

\vspace{-1mm}
\subsection{Problem statement}\label{subsec: problem statement}
\vspace{-2mm}

The EB estimator is widely used since it often provides a favorable balance between estimation accuracy and computational tractability. However, as shown in \cite[Example~1]{JWHWH26}, the performance of the EB estimator can noticeably degrade under small hyper-parameter estimation errors, which may arise from numerical issues in the optimization algorithm used. To handle this sensitivity, a generalized Bayes estimator $\hat{\bm\theta}^{\Bayes}(\pi_{\star})$ was constructed in \cite[Theorem~2]{JWHWH26} with weighting function
\begin{subequations}\label{eq: constructed Bayes weighting function}
\noeqref{eq: def of pi_star}\noeqref{eq: def of eta_b_star}
\begin{align}\label{eq: def of pi_star}
\pi_{\star}(\bm\theta)\coloneqq& \pi(\bm\theta|\bm\eta_{\tb\star}(\bm\theta)),\\
\label{eq: def of eta_b_star}
\bm\eta_{\tb\star}(\bm\theta)=&{\argmin}_{\bm\eta\in\mathcal{D}_{\eta}}-\log[\pi(\bm\theta|\bm\eta)].
\end{align}
\end{subequations}
Given a family of EB weighting functions $\pi(\bm\theta|\bm\eta)$, the constructed estimator $\hat{\bm\theta}^{\Bayes}(\pi_{\star})$ is shown to have the same excess mean squared error (XMSE)\footnote{The XMSE, first introduced in \cite{JCWH26}, is a second-order quantity of the MSE difference between the estimator of interest and the ML estimator. More specifically, the XMSE of an estimator $\hat{\bm\theta}_{N}$ is defined as
\begin{align*}
\XMSE(\hat{\bm\theta}_{N})\coloneqq \lim_{N\to\infty}N^2\left[\MSE(\hat{\bm\theta}_{N})-\MSE(\hat{\bm\theta}^{\ML}) \right]
\end{align*}
provided the limit exists. The explicit expressions for $\XMSE(\hat{\bm\theta}^{\Bayes})$ and $\XMSE(\hat{\bm\theta}^{\EB}(\hat{\bm\eta}_{\EB}))$ can be found in \cite[Theorem~2 and Corollary~2.1]{JCWH26} and \cite[Theorem~1]{JWHWH26}.
} as the EB estimator $\hat{\bm\theta}^{\EB}(\hat{\bm\eta}_{\EB})$, while exhibiting reduced sensitivity to small hyper-parameter perturbations. Thus, $\hat{\bm\theta}^{\Bayes}(\pi_{\star})$ is also called the XMSE-matching Bayes estimator. Before recalling the sensitivity result given in \cite[Theorem~3]{JWHWH26}, we first let $\delta\bm\eta\in\R^{n_{\eta}}$ and $\delta\bm\eta(\bm\theta):\R^{n_{\theta}}\to\R^{n_{\eta}}$ denote the perturbations of $\hat{\bm\eta}_{\EB}$ and $\bm\eta_{\tb\star}(\bm\theta)$, whose magnitudes are quantified by $\|\delta\bm\eta\|_{2}$ and 
\begin{align}\label{eq: magnitude of hyperparameter perturbation}
\|\delta\bm\eta\|_{\infty}\coloneqq {\sup}_{\bm\theta}\|\delta\bm\eta(\bm\theta)\|_{2},
\end{align}
respectively. The resulting perturbed EB and Bayes estimates are denoted $\hat{\bm\theta}^{\EB}(\tilde{\bm\eta}_{\EB})$ and $\hat{\bm\theta}^{\Bayes}(\tilde{\pi}_{\star})$, where 
\begin{gather}\label{eq: EB hyper-parameter perturbation}
\tilde{\bm\eta}_{\EB}\coloneqq \hat{\bm\eta}_{\EB}+\delta\bm\eta,\\
\label{eq: Bayes hyper-parameter perturbation}
\tilde{\pi}_{\star}(\bm\theta)=\pi(\bm\theta|\tilde{\bm\eta}_{\tb\star}(\bm\theta))\ \text{with}\ 
\tilde{\bm\eta}_{\tb\star}(\bm\theta)\coloneqq \bm\eta_{\tb\star}(\bm\theta)+\delta\bm\eta(\bm\theta).
\end{gather}
The following assumptions are also required.

\begin{assumption}\label{asp: limit of regression matrix}
We have $\lim_{N\to\infty}\mathbf{\Phi}^{\top}\mathbf{\Phi}/N=\mathbf{\Sigma}\succ 0$.
\end{assumption}

\begin{assumption}\label{asp: regularity conditions for EB hyperparameter estimator}
\begin{enumerate}
\item[]
\item[1)] The feasible set $\mathcal{D}_{\eta}$ is compact, and $-\log[\pi(\bm\theta_{0}|\bm\eta)]$ has a unique minimizer $\bm\eta_{\tb\star}(\bm\theta_{0})$, which lies in the interior of $\mathcal{D}_{\eta}$.
% \begin{align}\label{eq: def of eta_star}
% \bm\eta_{\tb\star}(\bm\theta_{0})\coloneqq \argmin_{\bm\eta\in\mathcal{D}_{\eta}}-\log[\pi(\bm\theta_{0}|\bm\eta)].
% \end{align}
Moreover, $\nabla_{\eta\eta}^2\log[\pi(\bm\theta_{0}|\bm\eta)]|_{\bm\eta=\bm\eta_{\tb\star}(\bm\theta_{0})}\prec 0$.
\item[2)] There exists an open neighborhood of $\{\bm\theta_{0}\}\times \mathcal{D}_{\eta}$ such that $\pi(\bm\theta|\bm\eta)$ is positive and three times continuously differentiable jointly in $(\bm\theta,\bm\eta)$.
% There also exists a neighborhood of $(\bm\theta_{0},\bm\eta_{\tb\star}(\bm\theta_{0}))$ such that $\log[\pi(\bm\theta|\bm\eta)]$ is three times continuously differentiable jointly in $(\bm\theta,\bm\eta)$. 
\item[3)] There exist $C,a>0$ such that 
\begin{gather*}
{\sup}_{\bm\eta\in\mathcal{D}_{\eta}}\left\{\pi(\bm\theta|\bm\eta)+\|\nabla_{\eta}\pi(\bm\theta|\bm\eta)\|_{2}+\|\nabla_{\eta\eta}^2\pi(\bm\theta|\bm\eta)\|_{2}\right\}\\
\leq C\exp(a\|\bm\theta\|_{2}^2).
\end{gather*}
\end{enumerate}
\end{assumption}

\begin{assumption}\label{asp: admissible perturbations}
\begin{enumerate}
\item[]
\item[1)] The perturbation segments $\mathcal{S}_{\EB}\coloneqq \{\hat{\bm\eta}_{\EB}+t\delta\bm\eta: t\in[0,1]\}$ and $\mathcal{S}_{\Bayes}(\bm\theta)\coloneqq \{\bm\eta_{\tb\star}(\bm\theta)+t\delta\bm\eta(\bm\theta): t\in[0,1]\}$ satisfy $\mathcal{S}_{\EB}\subseteq \mathcal{D}_{\eta}$ and $\mathcal{S}_{\Bayes}(\bm\theta)\subseteq \mathcal{D}_{\eta}$.
\item[2)] The EB weighting family $\pi(\bm\theta|\bm\eta)$ is twice continuously differentiable in $\bm\eta$ on an open neighborhood of both $\mathcal{S}_{\EB}$ and $\mathcal{S}_{\Bayes}(\bm\theta)$.
\item[3)] The Bayes perturbation function $\delta\bm\eta(\bm\theta)$ satisfies 
\begin{align}\label{eq: directional stationarity}
\left.[\nabla_{\eta}\pi(\bm\theta|\bm\eta)]^{\top}\delta\bm\eta(\bm\theta)\right|_{\bm\eta=\bm\eta_{\tb\star}(\bm\theta)}=0.
\end{align}
\end{enumerate}
\end{assumption}

\begin{remark}\label{rmk: explanation for assumptions}
Assumption~\ref{asp: limit of regression matrix} provides a large-sample informativity condition on the regression matrix. Assumption~\ref{asp: regularity conditions for EB hyperparameter estimator} imposes regularity conditions on $\pi(\bm\theta|\bm\eta)$. Assumption~\ref{asp: admissible perturbations} ensures that the perturbed hyper-parameters remain feasible and establishes the regularity conditions required for the perturbation analysis. Further details are provided in \cite[Remarks~1 and~7]{JWHWH26}. 
\end{remark}

We then recall the sensitivity analysis of the EB estimator and the corresponding XMSE-matching Bayes estimator in \cite[Theorem~3]{JWHWH26}.

\begin{lemma}\label{lemma: representation of Bayes estimator and its property}
Under Assumptions~\ref{asp: limit of regression matrix}--\ref{asp: admissible perturbations}, for sufficiently large $N$ and for fixed observed data, we have\footnote{Here, $f(x)=O(g(x))$ as $x\to 0$ means that there exist $C,r>0$, independent of $x$, such that $|f(x)|\leq C|g(x)|$ for $0<|x|<r$.}
\begin{align}
\|\hat{\bm\theta}^{\EB}(\tilde{\bm\eta}_{\EB})-\hat{\bm\theta}^{\EB}(\hat{\bm\eta}_{\EB})\|_{2}=&O(\|\delta\bm\eta\|_{2}),\\
\|\hat{\bm\theta}^{\Bayes}(\tilde{\pi}_{\star})-\hat{\bm\theta}^{\Bayes}(\pi_{\star})\|_{2}=&O(\|\delta\bm\eta\|_{\infty}^2),
\end{align}
as $\|\delta\bm\eta\|_{2}\to 0$ and $\|\delta\bm\eta\|_{\infty}\to 0$, respectively, where $\|\delta\bm\eta\|_{\infty}$ is defined in \eqref{eq: magnitude of hyperparameter perturbation}.
\end{lemma}

Lemma~\ref{lemma: representation of Bayes estimator and its property} shows that the EB estimate $\hat{\bm\theta}^{\EB}(\hat{\bm\eta}_{\EB})$, defined in \eqref{eq: def of EB estimator}, is at most first-order sensitive to the hyper-parameter perturbation $\delta\bm\eta$, whereas $\hat{\bm\theta}^{\Bayes}(\pi_{\star})$, with weighting function defined in \eqref{eq: constructed Bayes weighting function}, is at most second-order sensitive to the hyper-parameter perturbation $\delta\bm\eta(\bm\theta)$. The reduced sensitivity of the Bayes estimate itself naturally suggests improved robustness in estimation performance under hyper-parameter perturbations, which has also been observed in \cite[Figs.~3 and~5]{JWHWH26}. 

This observation motivates us to investigate whether such improved robustness can also be established directly at the level of estimation performance. To this end, we consider two performance measures, i.e., the MSE and the expected FIT (EFIT). For an estimator $\hat{\bm\theta}_{N}$, its MSE is defined in \eqref{eq: def of MSE}, while its EFIT is given by
\begin{align}
\label{eq: def of EFIT}
\EFIT(\hat{\bm\theta}_{N})\coloneqq& \E(\FIT(\hat{\bm\theta}_{N})),
\end{align}
where the expectation $\E(\cdot)$ is w.r.t. the noise $\bm{E}$, and
\begin{align*}
\FIT(\hat{\bm\theta}_{N})= 100\times \left(1-\tfrac{\|\hat{\bm\theta}_{N}-\bm\theta_{0}\|_{2}}{\|\bm\theta_{0}-\bar{\theta}_{0}\bm{1}_{n_\theta}\|_{2}} \right),\ \bar{\theta}_{0}=\tfrac{1}{n_{\theta}}{\sum}_{k}[\bm\theta_{0}]_{k}.
\end{align*}
Here, $\bm{1}_{n_\theta}\in\R^{n_\theta}$ denotes a column vector of ones, and it is implicitly assumed that $\|\bm\theta_{0}-\bar{\theta}_{0}\bm{1}_{n_\theta}\|_{2}\neq 0$. Accordingly, MSE and EFIT provide absolute and relative measures of estimator performance, respectively. Thus, the problem considered in this paper is summarized as follows:
\begin{itemize}
\item For $\hat{\bm\theta}^{\EB}(\hat{\bm\eta}_{\EB})$ in \eqref{eq: def of EB estimator} and $\hat{\bm\theta}^{\Bayes}(\pi_{\star})$ in \eqref{eq: def of Bayes estimator} with the weighting function $\pi_{\star}(\bm\theta)$ defined in \eqref{eq: constructed Bayes weighting function}, what are the respective sensitivities of their MSE and EFIT to hyper-parameter perturbations?
\end{itemize}

\section{Sensitivities of MSE and EFIT to Hyper-parameter Perturbations}\label{sec: performance sensitivities}
\vspace{-2mm}

As stated in Lemma~\ref{lemma: representation of Bayes estimator and its property}, the local sensitivity of the EB and Bayes estimates is derived for each fixed realization of the observed output $\bm{Y}$. By contrast, the MSE defined in \eqref{eq: def of MSE} and EFIT defined in \eqref{eq: def of EFIT} involve expectations w.r.t. the noise $\bm{E}$, or equivalently, w.r.t. the output $\bm{Y}$. Thus, it is \emph{not} straightforward to translate estimate-level sensitivity into performance-level sensitivity. To control the dependence of the estimate perturbations on $\bm{Y}$, we impose the following additional assumption.

\begin{assumption}\label{asp: lower bound of weighting function}
There exist $\tilde{C},\tilde{a}>0$ such that
\begin{align}
{\inf}_{\bm\eta\in\mathcal{D}_{\eta}}\pi(\bm\theta|\bm\eta)\geq \tilde{C}\exp(-\tilde{a}\|\bm\theta\|_{2}^2).
\end{align}
\end{assumption}

\begin{remark}\label{rmk: when will this assumption hold}
Assumption~\ref{asp: lower bound of weighting function} is mild and can be satisfied by a class of commonly used weighting families. For instance, we consider the Gaussian weighting family, i.e., 
\begin{align}\label{eq: Gaussian EB weighting family}
\pi(\bm\theta|\bm\eta)\ \text{denotes}\ \text{the}\ \text{pdf}\ \text{of}\ \bm\theta|\bm\eta\sim\mathcal{N}(\bm{0},\mathbf{P}(\bm\eta)),
\end{align}
where $\mathbf{P}(\bm\eta)\succ 0$ is known as the kernel matrix. If $\mathbf{P}(\bm\eta)$ is continuous on $\mathcal{D}_{\eta}$, there exist $0<\underline{\lambda}\leq \overline{\lambda}<\infty$ such that
\begin{align}
\underline{\lambda}\mathbf{I}_{n_\theta}\preceq \mathbf{P}(\bm\eta)\preceq \overline{\lambda}\mathbf{I}_{n_\theta}.
\end{align}
It follows that $[\det(\mathbf{P}(\bm\eta))]^{-\frac{1}{2}}\geq (\overline{\lambda})^{-\frac{n_{\theta}}{2}}$ and $\bm\theta^{\top}\mathbf{P}(\bm\eta)^{-1}\bm\theta\leq \|\bm\theta\|_{2}^2/\underline{\lambda}$ for every $\bm\theta\in\R^{n_{\theta}}$. Substituting this into
\begin{align*}
\pi(\bm\theta|\bm\eta)=(2\pi)^{-\frac{n_{\theta}}{2}}[\det(\mathbf{P}(\bm\eta))]^{-\frac{1}{2}}\exp\left[-\tfrac{1}{2}\bm\theta^{\top}\mathbf{P}(\bm\eta)^{-1}\bm\theta\right]
\end{align*}
yields $\inf_{\bm\eta\in\mathcal{D}_{\eta}}\pi(\bm\theta|\bm\eta)\geq (2\pi\overline{\lambda})^{-\frac{n_{\theta}}{2}}\exp[-\|\bm\theta\|_{2}^2/(2\underline{\lambda})]$. Thus, Assumption~\ref{asp: lower bound of weighting function} holds for the weighting family in \eqref{eq: Gaussian EB weighting family}.
\end{remark}

With this additional assumption, we first derive the sensitivity of the MSE to small hyper-parameter perturbations.

\begin{theorem}\label{thm: MSE perturbation analysis}
Under the model in \eqref{eq: linear regression model} and Assumptions~\ref{asp: limit of regression matrix}--\ref{asp: lower bound of weighting function}, for sufficiently large $N$, we have
\begin{align}\label{eq: MSE sensitivity EB}
|\MSE(\hat{\bm\theta}^{\EB}(\tilde{\bm\eta}_{\EB}))-\MSE(\hat{\bm\theta}^{\EB}(\hat{\bm\eta}_{\EB}))|=&O(\|\delta\bm\eta\|_{2}),\\
\label{eq: MSE sensitivity Bayes}
|\MSE(\hat{\bm\theta}^{\Bayes}(\tilde{\pi}_{\star}))-\MSE(\hat{\bm\theta}^{\Bayes}(\pi_{\star}))|=&O(\|\delta\bm\eta\|_{\infty}^2),\ \ \
\end{align}
as $\|\delta\bm\eta\|_{2}\to 0$ and $\|\delta\bm\eta\|_{\infty}\to 0$, respectively. 
\end{theorem}

Theorem~\ref{thm: MSE perturbation analysis} implies that $\MSE(\hat{\bm\theta}^{\EB}(\hat{\bm\eta}_{\EB}))$ is at most first-order sensitive to $\delta\bm\eta$, whereas $\MSE(\hat{\bm\theta}^{\Bayes}(\pi_{\star}))$ is at most second-order sensitive to $\delta\bm\eta(\bm\theta)$. This means that the MSE of the XMSE-matching Bayes estimate $\hat{\bm\theta}^{\Bayes}(\pi_{\star})$ exhibits better robustness to small hyper-parameter perturbations.

We next consider the sensitivity of EFIT to small hyper-parameter perturbations.

\begin{theorem}\label{thm: EFIT perturbation analysis}
Under the model in \eqref{eq: linear regression model} and Assumptions~\ref{asp: limit of regression matrix}--\ref{asp: lower bound of weighting function}, for sufficiently large $N$, we have
\begin{align}\label{eq: EFIT sensitivity EB}
|\EFIT(\hat{\bm\theta}^{\EB}(\tilde{\bm\eta}_{\EB}))-\EFIT(\hat{\bm\theta}^{\EB}(\hat{\bm\eta}_{\EB}))|=&O(\|\delta\bm\eta\|_{2}),\\
\label{eq: EFIT sensitivity Bayes}
|\EFIT(\hat{\bm\theta}^{\Bayes}(\tilde{\pi}_{\star}))-\EFIT(\hat{\bm\theta}^{\Bayes}(\pi_{\star}))|=&O(\|\delta\bm\eta\|_{\infty}^2),\quad
\end{align}
as $\|\delta\bm\eta\|_{2}\to 0$ and $\|\delta\bm\eta\|_{\infty}\to 0$, respectively. 
\end{theorem}

Theorems~\ref{thm: MSE perturbation analysis}--\ref{thm: EFIT perturbation analysis}, together with Lemma~\ref{lemma: representation of Bayes estimator and its property}, show that, compared with $\hat{\bm\theta}^{\EB}(\hat{\bm\eta}_{\EB})$, the XMSE-matching Bayes estimator $\hat{\bm\theta}^{\Bayes}(\pi_{\star})$ exhibits improved local robustness to small hyper-parameter perturbations, both at the estimate level and at the performance level, where the latter is measured by MSE in \eqref{eq: def of MSE} and EFIT in \eqref{eq: def of EFIT}.

\section{Numerical Simulation}\label{sec: simulation}
\vspace{-2mm}

In this section, we consider the Gaussian weighting family in \eqref{eq: Gaussian EB weighting family} and use the diagonal-correlated (DC) kernel \cite[(49b)]{COL12a}, given by
\begin{subequations}\label{eq: def of DC kernel}
\noeqref{eq: representation of DC kernel}\noeqref{eq: feasible set of DC kernel}
\begin{gather}\label{eq: representation of DC kernel}
[\mathbf{P}(\bm\eta)]_{k,l}=c\alpha^{(k+l)/2}\gamma^{|k-l|},\ \bm\eta=[c,\alpha,\gamma]^{\top},\\
\label{eq: feasible set of DC kernel}
\mathcal{D}_{\eta}=\{\underline{c}\leq c\leq \overline{c},\ \underline{\alpha}\leq \alpha\leq \overline{\alpha}, \underline{\gamma}\leq \gamma\leq \overline{\gamma}\},
\end{gather}
\end{subequations}
where $k,l=1,\cdots,n_{\theta}$, and $\underline{c},\overline{c}>0$, $0<\underline{\alpha},\overline{\alpha}<1$, and $-1<\underline{\gamma},\overline{\gamma}<1$ denote the bounds of the hyper-parameters. Here, $c$ controls the overall scale, $\alpha$ determines the exponential decay rate of the impulse response coefficients, and $\gamma$ alters their correlation across different lags. Using this EB weighting family, we perform numerical simulations to show the performance-level sensitivity of the EB and Bayes estimators to hyper-parameter perturbations. 

\vspace{-2mm}
\subsection{Simulation setup}\label{subsec: simulation setup}
\vspace{-2mm}

We follow the simulation setup in \cite[Example~1]{JWHWH26} to generate $100$ systems, truncate their impulse responses at $n_{\theta}=20$, and for each system, generate the regression matrix with $N=80$ and $N_{\text{MC}}=100$ output realizations. We then implement $\hat{\bm\theta}^{\ML}$ in \eqref{eq: def of ML estimator}, $\hat{\bm\theta}^{\EB}(\hat{\bm\eta}_{\EB})$ in \eqref{eq: def of EB estimator} using the weighting family in \eqref{eq: Gaussian EB weighting family} and the parametrization in \eqref{eq: def of DC kernel}, and $\hat{\bm\theta}^{\Bayes}(\pi_{\star})$ with weighting function in \eqref{eq: constructed Bayes weighting function}. For \eqref{eq: def of DC kernel}, we set $\underline{c}=\exp(-60)$, $\overline{c}=\exp(60)$, $\underline{\alpha}=10^{-4}$, $\overline{\alpha}=1-10^{-4}$, $\underline{\gamma}=-1+10^{-4}$, and $\overline{\gamma}=1-10^{-4}$.

To implement $\hat{\bm\theta}^{\EB}(\hat{\bm\eta}_{\EB})$, we use \cite[Algorithm~1]{CCL17}, which exploits the maximum entropy properties of the DC kernel in \eqref{eq: def of DC kernel}. To compute $\hat{\bm\eta}_{\EB}$, we first perform a grid search over the three hyper-parameters to obtain a good initial point. Specifically, we set $c=\check{c}\|\hat{\bm\theta}^{\ML}\|_{2}^2/n_{\theta}$ with $\check{c}$ selected by the MATLAB command \lstinline[style=Matlab-editor]{logspace(-3,3,7)}, select $\alpha$ by \lstinline[style=Matlab-editor]{linspace(0.5,0.95,10)}, and select $\gamma$ by \lstinline[style=Matlab-editor]{linspace(-0.95,0.95,5)}. After selecting the initial point, we then use \lstinline[style=Matlab-editor]{fminsearch} for local refinement.

To implement $\hat{\bm\theta}^{\Bayes}(\pi_{\star})$, we use the importance sampling (IS) method in \cite[Algorithm~1]{JWHWH26}. For each given $\bm\theta$, let $\bm\eta_{\tb\star}(\bm\theta)=[c_{\tb\star},\alpha_{\tb\star},\gamma_{\tb\star}]^{\top}$. As noted in \cite[(25)]{JWHWH26}, when $c_{\tb\star}$ lies in the interior of $\mathcal{D}_{\eta}$, it can be expressed in closed form and profiled out. By \cite[Proposition~\Rmnum{4}.2]{CCL17} and \cite[Corollary~2.2]{JWHWH26}, the other hyper-parameters can be computed by
\begin{align}
\alpha_{\tb\star},\gamma_{\tb\star}=&{\argmin}_{\alpha\in[\underline{\alpha},\overline{\alpha}],\gamma\in[\underline{\gamma},\overline{\gamma}]}\widetilde{W}_{\tb}(\alpha,\gamma;\bm\theta),\\
\widetilde{W}_{\tb}(\alpha,\gamma;\bm\theta)=&n_{\theta}+n_{\theta}\log\Big[\tfrac{1}{n_{\theta}}\Big\{\tfrac{[\bm\theta]_{1}^2}{\alpha}+\tfrac{1}{1-\gamma^2}\\
&\times{\textstyle\sum}_{k=1}^{n_{\theta}-1}\left(\tfrac{[\bm\theta]_{k+1}}{\alpha^{(k+1)/2}}-\tfrac{\gamma[\bm\theta]_{k}}{\alpha^{k/2}} \right)^2 \Big\}\Big]\\
&+\tfrac{n_{\theta}(n_{\theta}+1)}{2}\log(\alpha)+(n_{\theta}-1)\log(1-\gamma^2).
\end{align}
The local robustness of $\hat{\bm\theta}^{\Bayes}(\pi_{\star})$ allows $\bm\eta_{\tb\star}(\bm\theta)$ to be numerically computed more coarsely than $\hat{\bm\eta}_{\EB}$. Therefore, for each $\bm\theta$, we only search over the grids $\alpha\in\{0.5,0.6,\cdots,0.9\}$ and $\gamma\in\{-0.95,-0.475,\cdots,0.95\}$. To balance the numerical accuracy and computation time, we set the number of IS samples to $6\times 10^{3}$.

The average performance of these estimators is evaluated as follows. For each system, we calculate the sample MSE and average FIT over $N_{\text{MC}}$ simulations, and then average these performance measures over the $100$ systems.

To show the sensitivity to hyper-parameter perturbations, we perturb one hyper-parameter at a time and keep the other two fixed. For example, for the decay rate hyper-parameter $\alpha$, we perturb $\hat{\alpha}_{\EB}$ and ${\alpha}_{\tb\star}(\bm\theta)$ by setting $\tilde{\alpha}_{\EB}=\hat{\alpha}_{\EB}+\delta\alpha$ and $\tilde{\alpha}_{\tb\star}(\bm\theta)={\alpha}_{\tb\star}(\bm\theta)+\delta\alpha$, where $\delta\alpha=-6\times 10^{-2},-4\times 10^{-2},\cdots,6\times 10^{-2}$. Let $\tilde{\bm\theta}_{N}$ and $\hat{\bm\theta}_{N}$ denote the perturbed and original estimators, respectively. To measure the corresponding performance changes, we define $\text{sample}\ \delta\!\MSE=\text{sample}\ \MSE(\tilde{\bm\theta}_{N}) - \text{sample}\ \MSE(\hat{\bm\theta}_{N})$ and $\text{average}\ \delta\!\FIT=\text{average}\ \FIT(\tilde{\bm\theta}_{N}) - \text{average}\ \FIT(\hat{\bm\theta}_{N})$.
% \begin{align*}
% \text{sample}\ \delta\!\MSE=&\text{sample}\ \MSE(\tilde{\bm\theta}_{N}) - \text{sample}\ \MSE(\hat{\bm\theta}_{N}),\\
% \text{average}\ \delta\!\FIT=&\text{average}\ \FIT(\tilde{\bm\theta}_{N}) - \text{average}\ \FIT(\hat{\bm\theta}_{N}).
% \end{align*}

\vspace{-2mm}
\subsection{Simulation results}\label{subsec: simulation results}
\vspace{-2mm}

\begin{figure}[!htbp]
\centering
\includegraphics[width=0.76\linewidth]{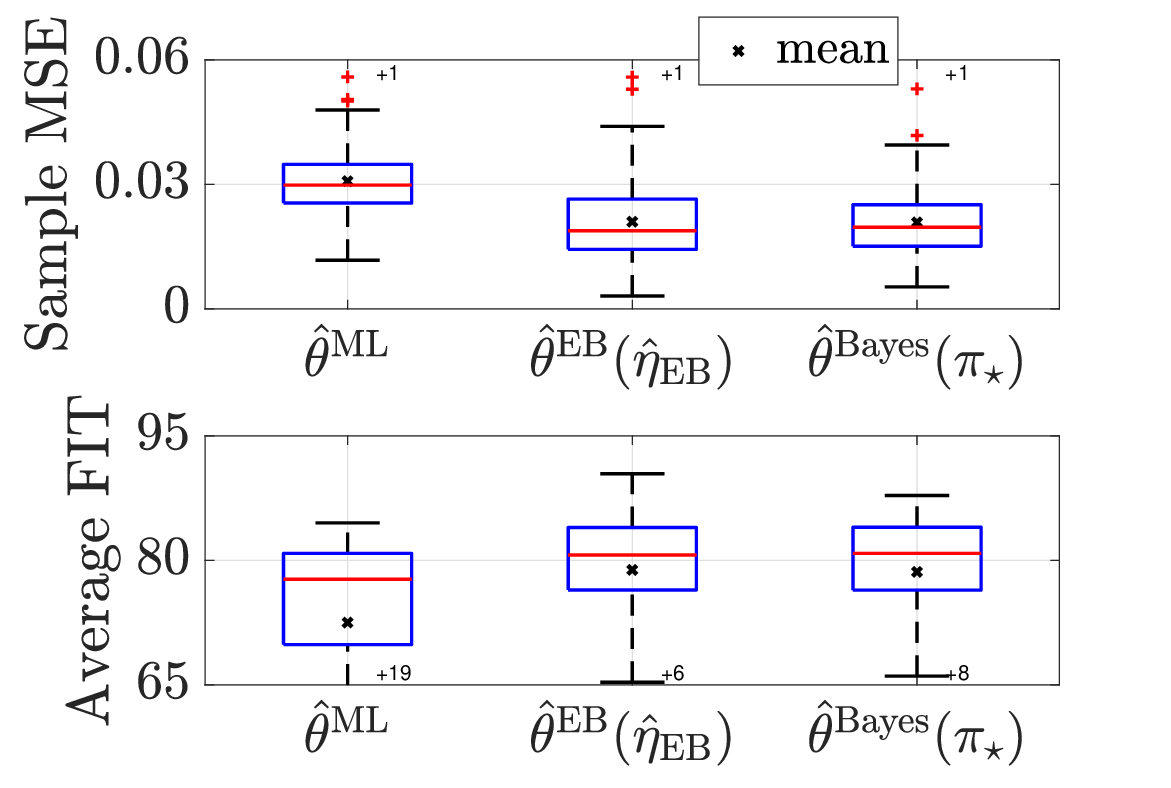}
\vspace{-3mm}
\caption{Boxplots of sample MSE (top panel) and average FIT (bottom panel) of $\hat{\bm\theta}^{\ML}$, $\hat{\bm\theta}^{\EB}(\hat{\bm\eta}_{\EB})$, and $\hat{\bm\theta}^{\Bayes}(\pi_{\star})$}
\label{fig: FIT_DC_n20N80}
\end{figure}

\begin{figure}[!htbp]
\centering
\includegraphics[width=0.76\linewidth]{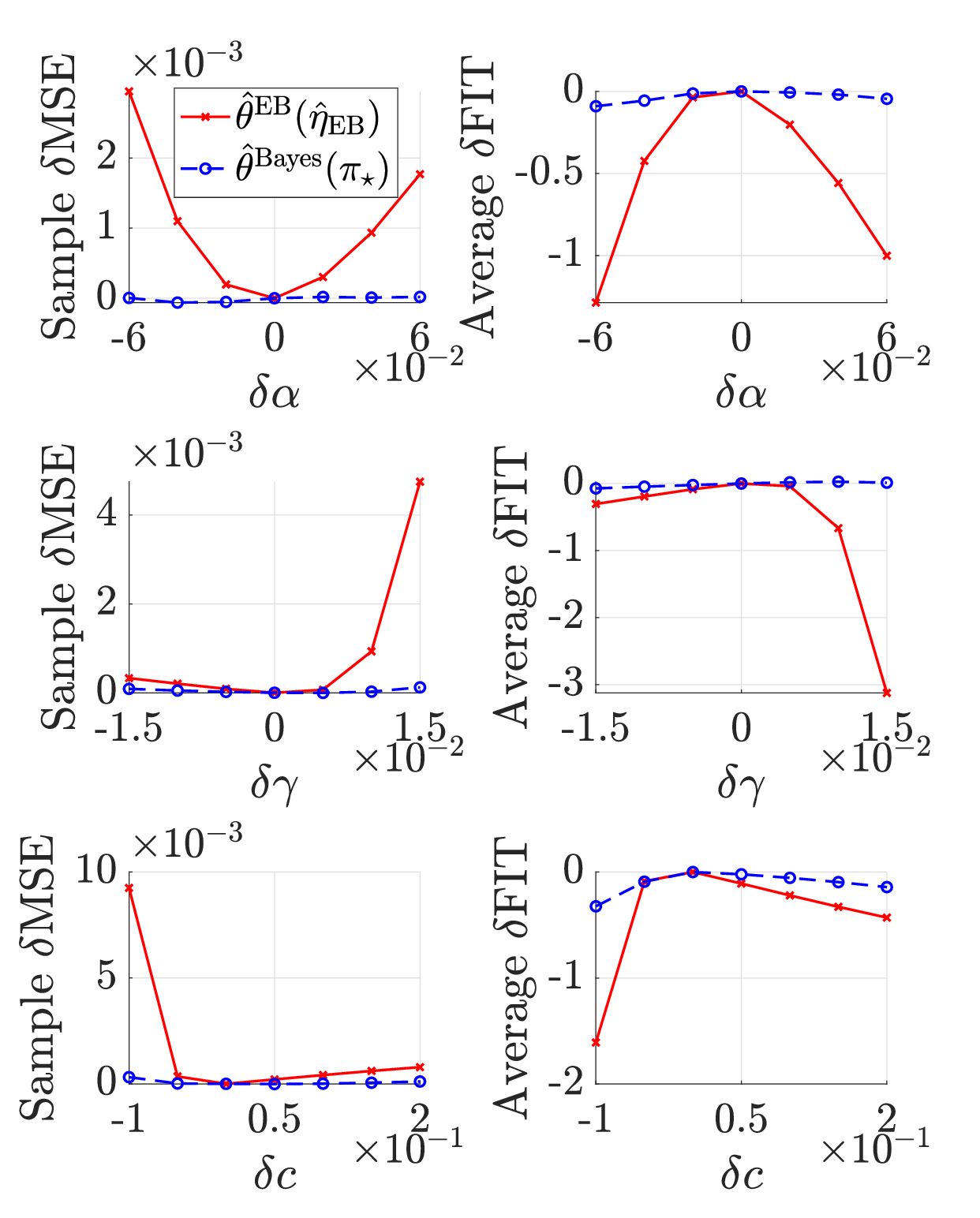}
\vspace{-3mm}
\caption{Sample means of sample $\delta$MSE and average $\delta$FIT of $\hat{\bm\theta}^{\EB}(\hat{\bm\eta}_{\EB})$ and $\hat{\bm\theta}^{\Bayes}(\pi_{\star})$ under perturbations $\delta\alpha$ (top row), $\delta\gamma$ (middle row), and $\delta\log(c)$ (bottom row). }
\label{fig: perturbation_TC_n20N80}
\end{figure}

As shown in Fig.~\ref{fig: FIT_DC_n20N80} and Table~\ref{table: computation time of EB using Gaussian}, $\hat{\bm\theta}^{\EB}(\hat{\bm\eta}_{\EB})$ and $\hat{\bm\theta}^{\Bayes}(\pi_{\star})$ outperform $\hat{\bm\theta}^{\ML}$, and are comparable in terms of computation time and estimation accuracy. This provides empirical support for the XMSE-matching result in \cite[Theorem~2]{JWHWH26} and the computational complexity analysis in \cite[Section~\Rmnum{5}]{JWHWH26}. In Fig.~\ref{fig: perturbation_TC_n20N80}, we compare the performance sensitivity of the two estimators to different hyper-parameter perturbations. We can observe that the average performance of $\hat{\bm\theta}^{\Bayes}(\pi_{\star})$ is locally more robust than that of $\hat{\bm\theta}^{\EB}(\hat{\bm\eta}_{\EB})$. This observation is consistent with Theorems~\ref{thm: MSE perturbation analysis}--\ref{thm: EFIT perturbation analysis}.

\begin{table}[!htbp]
\centering
\caption{Sample means of sample MSE and average FIT, and the total computation time of $\hat{\bm\theta}^{\ML}$, $\hat{\bm\theta}^{\EB}(\hat{\bm\eta}_{\EB})$, and $\hat{\bm\theta}^{\Bayes}(\pi_{\star})$.}
\vspace{-2mm}
\label{table: computation time of EB using Gaussian}
\resizebox{0.76\hsize}{!}{
\begin{tabular}{cccc}
\hline
\centering
estimator & $\hat{\bm\theta}^{\ML}$ & $\hat{\bm\theta}^{\EB}(\hat{\bm\eta}_{\EB})$ & $\hat{\bm\theta}^{\Bayes}(\pi_{\star})$ \\
\hline
sample MSE & $3.08\times 10^{-2}$ & $2.10\times 10^{-2}$ & $2.08\times 10^{-2}$  \\
average FIT & $72.51$ & $78.86$ & $78.61$ \\
\makecell[c]{computation\\ time (s)} & - & $84.07$ & $68.50$ \\
\hline
\end{tabular}}
\end{table}

% \begin{figure}[!htbp]
% \centering
% \begin{subfigure}[b]{0.8\linewidth}
%  \includegraphics[width=\linewidth]{Fig/Gaussian_DC_pert_c.eps}
% \caption{}
% \label{fig: delta_c DC}
% \end{subfigure}
% %
% \begin{subfigure}[b]{0.8\linewidth}
%  \includegraphics[width=\linewidth]{Fig/Gaussian_DC_pert_alpha.eps}
% \caption{}
% \label{fig: delta_alpha DC}
% \end{subfigure}
% %
% \begin{subfigure}[b]{0.8\linewidth}
%  \includegraphics[width=\linewidth]{Fig/Gaussian_DC_pert_gamma.eps}
% \caption{}
% \label{fig: delta_gamma DC}
% \end{subfigure}
% \caption{Sample means of sample $\delta$MSE and average $\delta$FIT of $\hat{\bm\theta}^{\EB}(\hat{\bm\eta}_{\EB})$ and $\hat{\bm\theta}^{\Bayes}(\pi_{\star})$ for $n_{\theta}=20$ and $N=80$. Panel (a): performance changes due to $\delta\log(c)$. Panel (b): performance changes due to $\delta\alpha$. Panel (c): performance changes due to $\delta\gamma$. }
% \label{fig: perturbation_TC_n20N80}
% \end{figure}

\section{Conclusion}\label{sec: conclusion}

\vspace{-2mm}

This paper considers the linear regression model with additive Gaussian distributed noise. It focuses on the empirical Bayes (EB) estimator and its corresponding generalized Bayes estimator with the same excess mean squared error (XMSE). The XMSE is a second-order asymptotic and analytical measure of the mean squared error (MSE) difference between the estimator of interest and the maximum likelihood estimator. This paper shows that, in comparison with the EB estimator, the XMSE-matching Bayes estimator exhibits improved robustness in estimation accuracy under small hyper-parameter perturbations, which is measured by MSE and expected FIT. A possible direction for future work is to extend the construction of the XMSE-matching Bayes estimator and its local sensitivity analysis to more general parametric models.

\vspace{-2mm}
\section*{DECLARATION OF GENERATIVE AI AND AI-ASSISTED TECHNOLOGIES IN THE WRITING PROCESS}
\vspace{-2mm}

During the preparation of this work, the authors used ChatGPT to improve the grammar and readability of this manuscript. After using this tool/service, the authors reviewed and edited the content as needed and take full responsibility for the content of the publication.

\vspace{-2mm}
\bibliography{database}             % bib file to produce the bibliography
                                                     % with bibtex (preferred)
                                                   
%\begin{thebibliography}{xx}  % you can also add the bibliography by hand

%\bibitem[Able(1956)]{Abl:56}
%B.C. Able.
%\newblock Nucleic acid content of microscope.
%\newblock \emph{Nature}, 135:\penalty0 7--9, 1956.

%\bibitem[Able et~al.(1954)Able, Tagg, and Rush]{AbTaRu:54}
%B.C. Able, R.A. Tagg, and M.~Rush.
%\newblock Enzyme-catalyzed cellular transanimations.
%\newblock In A.F. Round, editor, \emph{Advances in Enzymology}, volume~2, pages
%  125--247. Academic Press, New York, 3rd edition, 1954.

%\bibitem[Keohane(1958)]{Keo:58}
%\newblock \emph{Power and Interdependence: World Politics in Transitions}.
%\newblock Little, Brown \& Co., Boston, 1958.

%\bibitem[Powers(1985)]{Pow:85}
%\newblock Is there a way out?
%\newblock \emph{Harpers}, pages 35--47, June 1985.

%\bibitem[Soukhanov(1992)]{Heritage:92}
%\newblock \emph{{The American Heritage. Dictionary of the American Language}}.
%\newblock Houghton Mifflin Company, 1992.

%\end{thebibliography}

\vspace{-2mm}

\appendix
\section{Proof of Theorem~\ref{thm: MSE perturbation analysis}} \label{subsec: proof of MSE perturbation analysis}

\vspace{-2mm}

For convenience, we let $\hat{\bm\theta}_{N}\in\R^{n_{\theta}}$ and $\tilde{\bm\theta}_{N}\in\R^{n_{\theta}}$ denote the EB/Bayes estimate and its corresponding perturbed estimate, respectively. Define the estimate perturbation as
\begin{align}\label{eq: def of delta_theta general}
\Delta\bm\theta\coloneqq \tilde{\bm\theta}_{N}-\hat{\bm\theta}_{N}.
\end{align}
By \eqref{eq: def of MSE}, we first decompose the MSE difference as follows,
\begin{align*}
\MSE(\tilde{\bm\theta}_{N})-\MSE(\hat{\bm\theta}_{N})
%=&\E[\|\Delta\bm\theta+\hat{\bm\theta}_{N}-\bm\theta_{0}\|_{2}^2-\|\hat{\bm\theta}_{N}-\bm\theta_{0}\|_{2}^2 ]\nonumber\\
=&2\E[(\hat{\bm\theta}_{N}-\bm\theta_{0})^{\top}\Delta\bm\theta]+\E(\|\Delta\bm\theta\|_{2}^2).
\end{align*}
Using the Cauchy-Schwarz inequality, we have
\begin{align}
&|\MSE(\tilde{\bm\theta}_{N})-\MSE(\hat{\bm\theta}_{N})|\\
\label{eq: upper bound of MSE perturbation}
\leq& 2[\MSE(\hat{\bm\theta}_{N})]^{1/2}[\E(\|\Delta\bm\theta\|_{2}^2)]^{1/2}+\E(\|\Delta\bm\theta\|_{2}^2).
\end{align}
This motivates us to derive the sensitivity of $\E(\|\Delta\bm\theta\|_{2}^2)$ to hyper-parameter perturbations. 

Before analyzing the sensitivity of $\E(\|\Delta\bm\theta\|_{2}^2)$, we establish several bounds, which will be used in the following analysis. As noted in \cite[Appendix~A.4]{JCWH26}, we have
\begin{align}\label{eq: rewritten formulation of likelihood}
p(\bm{Y}|\bm\theta)=\mathcal{C}_{N}(\bm{Y})\ell_{N}(\bm\theta;\hat{\bm\theta}^{\ML}),
\end{align}
where $\mathcal{C}_{N}(\bm{Y})>0$ is independent of $\bm\theta$, and
\begin{align*}
\ell_{N}(\bm\theta;\hat{\bm\theta}^{\ML})\coloneqq\exp [-\tfrac{1}{2\sigma^2}(\bm\theta-\hat{\bm\theta}^{\ML})^{\top}(\mathbf{\Phi}^{\top}\mathbf{\Phi})(\bm\theta-\hat{\bm\theta}^{\ML})].
\end{align*}
Let $C,a>0$ be the constants in Item~$3)$ of Assumption~\ref{asp: regularity conditions for EB hyperparameter estimator}, and $\tilde{C},\tilde{a}>0$ be those in Assumption~\ref{asp: lower bound of weighting function}. Using
\begin{align*}
\|\bm\theta\|_{2}^2=\|(\bm\theta-\hat{\bm\theta}^{\ML})+\hat{\bm\theta}^{\ML}\|_{2}^2\leq 2\|\bm\theta-\hat{\bm\theta}^{\ML}\|_{2}^2+2\|\hat{\bm\theta}^{\ML}\|_{2}^2,
\end{align*}
we then derive
\begin{align*}
&\ell_{N}(\bm\theta;\hat{\bm\theta}^{\ML})\exp(a\|\bm\theta\|_{2}^2)\leq \exp(2a\|\hat{\bm\theta}^{\ML}\|_{2}^2)\\
&\qquad\times\exp[-(\bm\theta-\hat{\bm\theta}^{\ML})^{\top}(\tfrac{\mathbf{\Phi}^{\top}\mathbf{\Phi}}{2\sigma^2}-2a\mathbf{I}_{n_\theta})(\bm\theta-\hat{\bm\theta}^{\ML})].
\end{align*}
For a sufficiently large $N$, Assumption~\ref{asp: limit of regression matrix} implies $\tfrac{\mathbf{\Phi}^{\top}\mathbf{\Phi}}{2\sigma^2}\allowbreak{}-2a\mathbf{I}_{n_{\theta}}\succ 0$. It follows that 
\begin{align}\label{eq: upper bound C_1}
{\textstyle\int}\ell_{N}(\bm\theta;\hat{\bm\theta}^{\ML})\exp(a\|\bm\theta\|_{2}^2)d\bm\theta\leq\mathcal{C}_{1,N}\exp(2a\|\hat{\bm\theta}^{\ML}\|_{2}^2),\quad\  
\end{align}
where 
\begin{align}
\mathcal{C}_{1,N}\coloneqq& {\textstyle\int}_{\R^{n_\theta}}\exp[-\bm{u}^{\top}(\tfrac{\mathbf{\Phi}^{\top}\mathbf{\Phi}}{2\sigma^2}-2a\mathbf{I}_{n_\theta})\bm{u}]d\bm{u}\\
=&\pi^{n_\theta/2}[\det(\tfrac{\mathbf{\Phi}^{\top}\mathbf{\Phi}}{2\sigma^2}-2a\mathbf{I}_{n_\theta})]^{-1/2}>0
\end{align}
with $\bm{u}\coloneqq\bm\theta-\hat{\bm\theta}^{\ML}$. Similarly, by using \eqref{eq: upper bound C_1} and 
\begin{align}
\|\bm\theta\|_{2}=\|\bm{u}+\hat{\bm\theta}^{\ML}\|_{2}\leq \|\bm{u}\|_{2}+\|\hat{\bm\theta}^{\ML}\|_{2},
\end{align}
we have
\begin{align*}
&{\textstyle\int}\|\bm\theta\|_{2}\ell_{N}(\bm\theta;\hat{\bm\theta}^{\ML})\exp(a\|\bm\theta\|_{2}^2)d\bm\theta
\leq \exp(2a\|\hat{\bm\theta}^{\ML}\|_{2}^2)\\
&\times \left[ {\textstyle\int} \|\bm{u}\|_{2}\exp[-\bm{u}^{\top}(\tfrac{\mathbf{\Phi}^{\top}\mathbf{\Phi}}{2\sigma^2}-2a\mathbf{I}_{n_\theta})\bm{u}]d\bm{u}+\|\hat{\bm\theta}^{\ML}\|_{2}\mathcal{C}_{1,N}\right].
\end{align*}
Let \scalebox{0.95}{$\mathcal{C}_{2,N}\coloneqq \max\{\mathcal{C}_{1,N},{\textstyle\int} \|\bm{u}\|_{2}\exp[-\bm{u}^{\top}(\tfrac{\mathbf{\Phi}^{\top}\mathbf{\Phi}}{2\sigma^2}-2a\mathbf{I}_{n_\theta})\bm{u}]d\bm{u}\}$.} We then derive
\begin{align}\label{eq: upper bound C_2}
&{\textstyle\int}\|\bm\theta\|_{2}\ell_{N}(\bm\theta;\hat{\bm\theta}^{\ML})\exp(a\|\bm\theta\|_{2}^2)d\bm\theta\nonumber\\
\leq& \mathcal{C}_{2,N}(1+\|\hat{\bm\theta}^{\ML}\|_{2})\exp(2a\|\hat{\bm\theta}^{\ML}\|_{2}^2).
\end{align}
In addition, by Assumption~\ref{asp: lower bound of weighting function}, we have
\begin{align}
&{\textstyle\int} \ell_{N}(\bm\theta;\hat{\bm\theta}^{\ML})\pi(\bm\theta|\bm\eta)d\bm\theta\\
\geq&  \tilde{C}\exp(-2\tilde{a}\|\hat{\bm\theta}^{\ML}\|_{2}^2)\\
&\times {\textstyle\int}\exp[-(\bm\theta-\hat{\bm\theta}^{\ML})^{\top}(\tfrac{\mathbf{\Phi}^{\top}\mathbf{\Phi}}{2\sigma^2}+2\tilde{a}\mathbf{I}_{n_\theta})(\bm\theta-\hat{\bm\theta}^{\ML})]d\bm\theta\\
\label{eq: lower bound C3}
\geq& \mathcal{C}_{3,N}\exp(-2\tilde{a}\|\hat{\bm\theta}^{\ML}\|_{2}^2),
\end{align}
where $\mathcal{C}_{3,N}\coloneqq \tilde{C}\pi^{n_{\theta}/2}[\det(\tfrac{\mathbf{\Phi}^{\top}\mathbf{\Phi}}{2\sigma^2}+2\tilde{a}\mathbf{I}_{n_\theta})]^{-1/2}$.

In what follows, we derive the sensitivity of $\E(\|\Delta\bm\theta^{\EB}\|_{2}^2)$ and $\E(\|\Delta\bm\theta^{\Bayes}\|_{2}^2)$, respectively, where $\Delta\bm\theta^{\EB}\!\coloneqq\! \hat{\bm\theta}^{\EB}(\tilde{\bm\eta}_{\EB})\allowbreak{}-\hat{\bm\theta}^{\EB}(\hat{\bm\eta}_{\EB})$ and $\Delta\bm\theta^{\Bayes}\!\coloneqq\! \hat{\bm\theta}^{\Bayes}(\tilde{\pi}_{\star})-\hat{\bm\theta}^{\Bayes}(\pi_{\star})$.

\emph{$\rmnum{1}$) Sensitivity of $\E(\|\Delta\bm\theta^{\EB}\|_{2}^2)$:} We first utilize the fundamental theorem of calculus to derive
\begin{align}
\pi(\bm\theta|\tilde{\bm\eta}_{\EB})-\pi(\bm\theta|\hat{\bm\eta}_{\EB})
={\textstyle\int}_{0}^{1}[\nabla_{\eta}\pi(\bm\theta|\hat{\bm\eta}_{\EB}+t\delta\bm\eta)]^{\top}\delta\bm\eta dt.
\end{align}
By Items~$2)$--$3)$ in Assumption~\ref{asp: regularity conditions for EB hyperparameter estimator} and Item~$1)$ in Assumption~\ref{asp: admissible perturbations}, we have
\begin{align}\label{eq: EB weighting perturbation}
\left|\pi(\bm\theta|\tilde{\bm\eta}_{\EB})-\pi(\bm\theta|\hat{\bm\eta}_{\EB})\right|\leq C\exp(a\|\bm\theta\|_{2}^2)\|\delta\bm\eta\|_{2}.
\end{align}
After canceling the common factor $\mathcal{C}_{N}(\bm{Y})$ in \eqref{eq: rewritten formulation of likelihood}, the EB estimator in \eqref{eq: def of EB estimator} can be represented as 
\begin{gather}
\hat{\bm\theta}^{\EB}(\hat{\bm\eta}_{\EB})={\bm{f}_{num}^{\EB}}/{f_{den}^{\EB}},\\
\bm{f}_{num}^{\EB}\coloneqq {\textstyle\int} \bm\theta\ell_{N}(\bm\theta;\hat{\bm\theta}^{\ML})\pi(\bm\theta|\hat{\bm\eta}_{\EB}) d\bm\theta,\\
f_{den}^{\EB}\coloneqq {\textstyle\int} \ell_{N}(\bm\theta;\hat{\bm\theta}^{\ML})\pi(\bm\theta|\hat{\bm\eta}_{\EB}) d\bm\theta.
\end{gather}
Similarly, we define $\tilde{\bm f}_{num}^{\EB}$ and $\tilde{f}_{den}^{\EB}$ by replacing $\pi(\bm\theta|\hat{\bm\eta}_{\EB})$ with $\pi(\bm\theta|\tilde{\bm\eta}_{\EB})$. Substituting these into $\Delta{\bm\theta}^{\EB}$ yields
\begin{align}
\Delta{\bm\theta}^{\EB}=&{\tilde{\bm{f}}_{num}^{\EB}}/{\tilde{f}_{den}^{\EB}}-{\bm{f}_{num}^{\EB}}/{f_{den}^{\EB}}\\
=&\tfrac{\tilde{\bm f}_{num}^{\EB}-\bm{f}_{num}^{\EB}}{\tilde{f}_{den}^{\EB}}+\bm{f}_{num}^{\EB}\left(\tfrac{1}{\tilde{f}_{den}^{\EB}}-\tfrac{1}{f_{den}^{\EB}} \right).
\end{align}
It follows that
\begin{align}
\|\Delta{\bm\theta}^{\EB}\|_{2}\leq \tfrac{\|\tilde{\bm f}_{num}^{\EB}-\bm{f}_{num}^{\EB}\|_{2}}{\tilde{f}_{den}^{\EB}}+\tfrac{\|\bm{f}_{num}^{\EB}\|_{2}|\tilde{f}_{den}^{\EB}-f_{den}^{\EB}|}{f_{den}^{\EB}\tilde{f}_{den}^{\EB}}.
\end{align}
By \eqref{eq: upper bound C_1}, \eqref{eq: upper bound C_2}, and \eqref{eq: EB weighting perturbation}, we obtain
\begin{align}\label{eq: upper bound of f_num_EB difference}
&\|\tilde{\bm f}_{num}^{\EB}-\bm{f}_{num}^{\EB}\|_{2}\nonumber\\
\leq& C\mathcal{C}_{2,N}(1+\|\hat{\bm\theta}^{\ML}\|_{2})\exp(2a\|\hat{\bm\theta}^{\ML}\|_{2}^2)\|\delta\bm\eta\|_{2},\\
\label{eq: upper bound of f_den_EB difference}\noeqref{eq: upper bound of f_den_EB difference}
&|\tilde{f}_{den}^{\EB}-f_{den}^{\EB}|\leq C\mathcal{C}_{1,N}\exp(2a\|\hat{\bm\theta}^{\ML}\|_{2}^2)\|\delta\bm\eta\|_{2}.
\end{align}
By Item~$3)$ in Assumption~\ref{asp: regularity conditions for EB hyperparameter estimator} and \eqref{eq: upper bound C_2}, we have
\begin{align}\label{eq: upper bound of f_num_EB}\noeqref{eq: upper bound of f_num_EB}
\|\bm{f}_{num}^{\EB}\|_{2}\leq C\mathcal{C}_{2,N}(1+\|\hat{\bm\theta}^{\ML}\|_{2})\exp(2a\|\hat{\bm\theta}^{\ML}\|_{2}^2).\quad
\end{align}
By Assumption~\ref{asp: lower bound of weighting function} and \eqref{eq: lower bound C3}, we have
\begin{align}\label{eq: upper bound of f_den_EB_inv}\noeqref{eq: upper bound of f_den_EB_inv}
(\tilde{f}_{den}^{\EB})^{-1}\leq& (\mathcal{C}_{3,N})^{-1}\exp(2\tilde{a}\|\hat{\bm\theta}^{\ML}\|_{2}^2),\\
\label{eq: upper bound of f_den_EB_tilde_inv}
(f_{den}^{\EB}\tilde{f}_{den}^{\EB})^{-1}\leq & (\mathcal{C}_{3,N})^{-2}\exp(4\tilde{a}\|\hat{\bm\theta}^{\ML}\|_{2}^2).
\end{align}
Combining the upper bounds in \eqref{eq: upper bound of f_num_EB difference}--\eqref{eq: upper bound of f_den_EB_tilde_inv}, there exists $\mathcal{C}_{N}^{\EB}>0$, independent of $\hat{\bm\theta}^{\ML}$ and $\delta\bm\eta$, such that
\begin{align*}
\|\Delta{\bm\theta}^{\EB}\|_{2}\leq \mathcal{C}_{N}^{\EB}(1+\|\hat{\bm\theta}^{\ML}\|_{2})\exp[4(a+\tilde{a})\|\hat{\bm\theta}^{\ML}\|_{2}^2]\|\delta\bm\eta\|_{2}.
\end{align*}
Since $(1+x)^2\leq 2\exp(x^2)$ for any $x\geq 0$, we further derive
\begin{align*}
\scalebox{0.98}{\medmuskip=2mu \thickmuskip=3mu $\E(\|\Delta{\bm\theta}^{\EB}\|_{2}^2)\leq 2(\mathcal{C}_{N}^{\EB})^2\E\{\exp[(8(a+\tilde{a})+1)\|\hat{\bm\theta}^{\ML}\|_{2}^2]\}\|\delta\bm\eta\|_{2}^2.$}
\end{align*}
Using $\hat{\bm\theta}^{\ML}\sim\mathcal{N}(\bm{\theta}_{0},\sigma^2(\mathbf{\Phi}^{\top}\mathbf{\Phi})^{-1})$, $\lim_{N\to\infty}(\mathbf{\Phi}^{\top}\mathbf{\Phi})^{-1}=0$ by Assumption~\ref{asp: limit of regression matrix}, and the standard Gaussian moment generating function, we derive $\E\{\exp[(8(a+\tilde{a})+1)\|\hat{\bm\theta}^{\ML}\|_{2}^2]\}<\infty$ for sufficiently large $N$. We therefore obtain
\begin{align}\label{eq: upper bound of expected square of delta_theta_EB}
\E(\|\Delta{\bm\theta}^{\EB}\|_{2}^2)=O(\|\delta\bm\eta\|_{2}^2).
\end{align}

\emph{$\rmnum{2})$ Sensitivity of $\E(\|\Delta{\bm\theta}^{\Bayes}\|_{2}^2)$:} We first derive the Taylor expansion of $\tilde{\pi}_{\star}(\bm\theta)-\pi_{\star}(\bm\theta)$ with integral remainder
\begin{align}
&\tilde{\pi}_{\star}(\bm\theta)-\pi_{\star}(\bm\theta)=[\nabla_{\eta}\pi(\bm\theta|\bm\eta)|_{\bm\eta=\bm\eta_{\tb\star}(\bm\theta)}]^{\top}\delta\bm\eta(\bm\theta)\\
&+{\textstyle\int}_{0}^{1}(1-t)\delta\bm\eta(\bm\theta)^{\top}[\nabla_{\eta\eta}^2\pi(\bm\theta|\bm\eta)|_{\bm\eta=\bm\eta_{\tb\star}(\bm\theta)+t\delta\bm\eta(\bm\theta)}]\delta\bm\eta(\bm\theta)dt.
\end{align}
By Item~$3)$ of Assumption~\ref{asp: admissible perturbations} and Item~$3$ of Assumption~\ref{asp: regularity conditions for EB hyperparameter estimator}, we have $|\tilde{\pi}_{\star}(\bm\theta)-\pi_{\star}(\bm\theta)|
\leq \tfrac{C}{2}\exp(a\|\bm\theta\|_{2}^2)\|\delta\bm\eta\|_{\infty}^2$.
% \begin{align}
% |\tilde{\pi}_{\star}(\bm\theta)-\pi_{\star}(\bm\theta)|
% %\leq \|\delta\bm\eta(\bm\theta)\|_{2}{\textstyle\int}_{0}^{1}(1-t)\|\nabla_{\eta\eta}^2\pi(\bm\theta|\bm\eta)|_{\bm\eta=\bm\eta_{\tb\star}(\bm\theta)+t\delta\bm\eta(\bm\theta)}\|_{2}dt
% \leq \tfrac{C}{2}\exp(a\|\bm\theta\|_{2}^2)\|\delta\bm\eta\|_{\infty}^2.
% \end{align}
Following the derivation of $\Delta\bm\theta^{\EB}$, we can also utilize \eqref{eq: upper bound C_1}--\eqref{eq: lower bound C3} to show that there exists $\mathcal{C}_{N}^{\Bayes}(\hat{\bm\theta}^{\ML})$, which is a function of $\hat{\bm\theta}^{\ML}$ and independent of $\delta\bm\eta(\bm\theta)$, such that 
\begin{align}
\|\Delta\bm\theta^{\Bayes}\|_{2}\leq \mathcal{C}_{N}^{\Bayes}(\hat{\bm\theta}^{\ML})\|\delta\bm\eta\|_{\infty}^2,
\end{align} 
and $\E[\mathcal{C}_{N}^{\Bayes}(\hat{\bm\theta}^{\ML})^2]<\infty$ for sufficiently large $N$. It yields
\begin{align}\label{eq: upper bound of expected square of delta_theta_Bayes}
\E(\|\Delta\bm\theta^{\Bayes}\|_{2}^2)\leq& \E[\mathcal{C}_{N}^{\Bayes}(\hat{\bm\theta}^{\ML})^2]\|\delta\bm\eta\|_{\infty}^4\nonumber\\
=&O(\|\delta\bm\eta\|_{\infty}^4).
\end{align}

Lastly, we substitute \eqref{eq: upper bound of expected square of delta_theta_EB}--\eqref{eq: upper bound of expected square of delta_theta_Bayes} into \eqref{eq: upper bound of MSE perturbation}, and combine this with $\MSE(\hat{\bm\theta}_{N})<\infty$ to derive \eqref{eq: MSE sensitivity EB}--\eqref{eq: MSE sensitivity Bayes}.

\vspace{-2mm}

\section{Proof of Theorem~\ref{thm: EFIT perturbation analysis}}

\vspace{-2mm}

For brevity, we still let $\hat{\bm\theta}_{N}$ and $\tilde{\bm\theta}_{N}$ represent the EB/Bayes estimator and the perturbed estimator, respectively.
Our first step is to rewrite the absolute EFIT difference as
\begin{align}
&|\EFIT(\tilde{\bm\theta}_{N})-\EFIT(\hat{\bm\theta}_{N})|\\
=&\tfrac{100}{\|\bm\theta_{0}-\overline{\theta}_{0}{\bm 1}_{n_\theta}\|_{2}}|\E(\|\hat{\bm\theta}_{N}-\bm\theta_{0}\|_{2})-\E(\|\tilde{\bm\theta}_{N}-\bm\theta_{0}\|_{2})|\\
\leq& \tfrac{100}{\|\bm\theta_{0}-\overline{\theta}_{0}{\bm 1}_{n_\theta}\|_{2}}\E[|\|\hat{\bm\theta}_{N}-\bm\theta_{0}\|_{2}-\|\tilde{\bm\theta}_{N}-\bm\theta_{0}\|_{2} |],
\end{align}
where we use the inequality $|\E(X)|\leq \E(|X|)$ for a random variable $X$. By using
\begin{align}
|\|\hat{\bm\theta}_{N}-\bm\theta_{0}\|_{2}-\|\tilde{\bm\theta}_{N}-\bm\theta_{0}\|_{2}|
% \leq& \|\hat{\bm\theta}_{N}-\bm\theta_{0}-(\tilde{\bm\theta}_{N}-\bm\theta_{0})\|_{2}\\
\leq&\|\tilde{\bm\theta}_{N}-\hat{\bm\theta}_{N}\|_{2}=\|\Delta\bm\theta\|_{2}
\end{align}
with $\Delta\bm\theta$ defined in \eqref{eq: def of delta_theta general}, we then derive
\begin{align}
&|\EFIT(\tilde{\bm\theta}_{N})-\EFIT(\hat{\bm\theta}_{N})|\\
\leq& \tfrac{100}{\|\bm\theta_{0}-\overline{\theta}_{0}{\bm 1}_{n_\theta}\|_{2}}\E(\|\Delta\bm\theta\|_{2})
\leq \tfrac{100}{\|\bm\theta_{0}-\overline{\theta}_{0}{\bm 1}_{n_\theta}\|_{2}}[\E(\|\Delta\bm\theta\|_{2}^2)]^{1/2},
\end{align}
where we use the Cauchy-Schwarz inequality for the last step. Finally, we substitute \eqref{eq: upper bound of expected square of delta_theta_EB}--\eqref{eq: upper bound of expected square of delta_theta_Bayes} into the inequality above to derive \eqref{eq: EFIT sensitivity EB}--\eqref{eq: EFIT sensitivity Bayes}, respectively.

\end{document}